\documentclass{amsart}

\usepackage{graphicx}
\usepackage{float}
\usepackage[hidelinks]{hyperref}
\usepackage[capitalise,noabbrev]{cleveref}

\newtheorem*{theorem}{Theorem}

\title{The Bessel and Basel problems}
\author{Romain Speciel}
\address{Department of Mathematics, Stanford University, Stanford, CA 94305, USA}
\email{rspeciel@stanford.edu}
\urladdr{\url{https://web.stanford.edu/~rspeciel/}}
\date{December 10, 2026}

\begin{document}

\begin{abstract}
	We provide a concise, accessible proof of P\'olya's conjecture for the disc by identifying zeros of Bessel functions with eigenvalues of a simple operator. Then, we explain how a dual application of the same core idea recovers Rayleigh's formula, a classical fact about Bessel functions, which in particular implies the solution to the Basel problem.
\end{abstract}

\maketitle

\section{Introduction}

We present a short and sweet proof of \textit{P\'olya's conjecture for the disc}, which dates back to 1954 \cite{Polya1954}.

\begin{theorem}
	Denote by $\lambda_k$ the $k$th Dirichlet eigenvalue of the Laplacian on the unit disc. For all $k\geq 1$,
	\[
		4k<\lambda_k.
	\]
\end{theorem}

\noindent This result was not known until 2022, when Filonov, Levitin, Polterovich, and Sher obtained in their remarkable paper \cite{FilonovLevitinPolterovichSher2023} an intricate proof by relating lattice counting problems to zeros of Bessel functions.  \cref{sec:background}, aimed at mathematicians in any field, provides a quick and  friendly review of the necessary background. The alternative proof presented in \cref{sec:polya_on_disc} spans a single page and employs essentially no technology beyond the spectral theorem. In particular, it could be included in an undergraduate PDE class (perhaps after some light handwaving) as an example of elegant AI-assisted progress. \cref{sec:rayleigh} then recasts the core idea to establish \textit{Rayleigh's formula} \cite{Rayleigh1873}, a classical statement about Bessel functions, by a dual argument. This in particular implies the solution to the Basel problem, namely that 
\begin{equation}\label{eq:Basel}
	\sum_{k=1}^\infty \frac{1}{k^2}=\frac{\pi^2}{6}.
\end{equation}

The content of this article is presented in an alternative version \cite{Speciel2026Blogging} alongside a short reflection on human mathematical writing, which the curious reader is invited to consult.

\begin{figure}[htpb]
	\centering
	\includegraphics{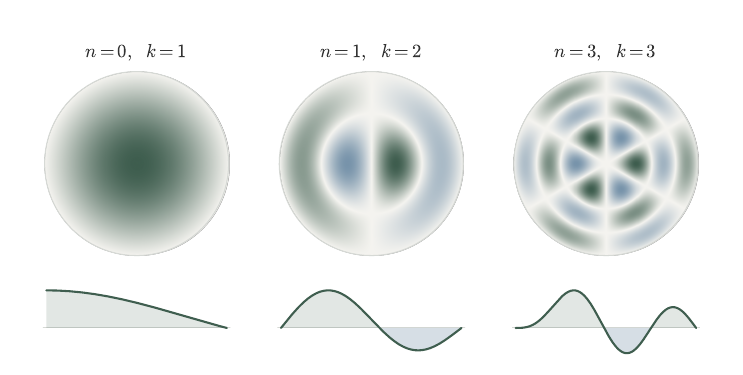}
	\caption{P\'olya's conjecture for the disc proposes a lower bound on its Dirichlet eigenvalues. Here are three Dirichlet eigenfunctions and their respective radial profiles. The corresponding eigenvalues are $j_{0,1}^2\approx 5.8$, $j_{1,2}^2\approx 49.2$, and $j_{3,3}^2\approx 169.4$.}
	\label{fig:eigenfunctions}
\end{figure}

\section{A bit of background}\label{sec:background}

We begin with a very quick overview of the mathematical objects at play, drawing from \cite{LevitinMangoubiPolterovich2023}. (To the experts among us, you may safely skip this, see you in \cref{sec:polya_on_disc}.) The \textit{Laplacian} of a smooth function $u$ on $\mathbb{R}^2$, given by $\Delta u =-\operatorname{div}(\nabla u)$, measures the difference between the value of $u$ at a point and its average at nearby points. It therefore naturally models phenomena such as heat flow or wave propagation. The Laplacian is expressed in Cartesian or polar coordinates as
\[
	\Delta u(x,y) =-\big(\partial_x^2+\partial_y^2\big)u(x,y) \quad\text{or}\quad \Delta u(r,\theta) =-\left(\partial_r^2+\frac{1}{r}\partial_r+\frac{1}{r^2}\partial_\theta^2\right)u(r,\theta),
\]
respectively. 

The classical \textit{Dirichlet problem} for the disc $\mathbb{D}=\{(x,y)\in \mathbb{R}^2 \,\colon\, x^2+y^2<1\}$ asks for nonzero solutions to the boundary value problem
\begin{equation}\label{eq:dir_problem}
	\begin{cases}
		\Delta u=\lambda u &\text{in }\mathbb{D},\\
		u=0&\text{on }\partial\mathbb{D}.
	\end{cases}
\end{equation}
The numbers $\lambda$ for which a solution occurs are the \textit{Dirichlet eigenvalues} of the disc. Together, these eigenvalues form a sequence called the  \textit{spectrum}. Each eigenvalue $\lambda$ is repeated in the spectrum according to the number of corresponding linearly independent solutions $u$ which Problem~\eqref{eq:dir_problem} admits. Such solutions $u$ are called \textit{Dirichlet eigenfunctions}. Write the spectrum as $0<\lambda_1\leq \lambda_2\leq \dots$, and recall (or learn) the Weyl law, which in the case of the disc states that
\[
	\lim_{k\to \infty}\frac{\lambda_k}{4 k}=1.
\]

P\'olya asked in 1954 if these asymptotics in fact give a lower bound on the eigenvalues \cite{Polya1954}. Explicitly, he conjectured that $4k< \lambda_k$, or equivalently that
\[
	N(\lambda)=\#\{\text{indices $k$ with }\lambda_k\leq  \lambda \}< \lambda/4 \quad\text{for all}\quad \lambda>0.
\]
Furthermore, P\'olya asserted that this should hold when considering Problem~\eqref{eq:dir_problem} for \textit{any} bounded open set of area $\pi$ in the plane, not just the disc. This question remains open, now over seventy years later. The case of the disc, though, was first proven in 2022 \cite{FilonovLevitinPolterovichSher2023}. As promised, we shall give in the next section a short and sweet alternative proof. But before doing so, let us review a few more facts about the Laplacian for the disc.

After applying the Fourier transform in the $\theta$ variable, any smooth function $u$ may be rewritten as
\[
	u(r,\theta)=\sum_{n\in \mathbb{Z}}a_n(r)e^{in\theta},\quad\text{where}\quad a_n(r)=\frac{1}{2\pi}\int_0^{2\pi}u(r,\theta)e^{-in\theta}\, d\theta.
\]
When $u$ is an eigenfunction with eigenvalue $\lambda$, applying the Laplacian in polar coordinates gives
\[
	r^2a_n''+ra_n'+(\lambda r^2-n^2)a_n=0.
\]
When rescaled to $\lambda=1$, this ordinary differential equation is called \textit{Bessel's equation}, and its solutions are the \textit{Bessel functions}. Those solutions which correspond to eigenfunctions of the disc are necessarily regular at the origin, and may be written down explicitly as a power series by formally applying the differential equation and solving term by term. Doing so, we obtain the solutions
\begin{equation}\label{eq:bessel_power_series}
	J_n(r)= \sum_{k=0}^\infty \frac{(-1)^k}{k!\, \Gamma(n+k+1)} \left(\frac{r}{2}\right)^{n+2k},
\end{equation}
and deduce that the radial terms $a_n(r)$ are multiples of $J_{|n|}(\sqrt{\lambda} r)$. The integer $n$ in \cref{eq:bessel_power_series} may be replaced by a real parameter $\alpha\in \mathbb{R}$, which we call the \textit{order} of the Bessel function. When $\alpha$ is not an integer, the resulting function will no longer correspond to an eigenfunction for the disc, but it remains an interesting object which will feature in the next two sections.

\begin{figure}[htbp]
	\centering
	\includegraphics{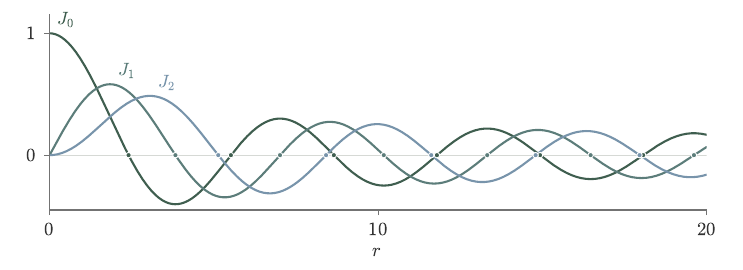}
	\caption{The first three Bessel functions, with their positive zeros marked. The square of each zero gives a Dirichlet eigenvalue of the disc.}
\end{figure}

To impose the boundary condition of Problem~\eqref{eq:dir_problem}, rescale the radial variable by the zeros of the Bessel functions. Denoting by $j_{n,k}$ the $k$th positive zero of $J_n$, we thus obtain the eigenbasis
\[
	u_{n,k}(r,\theta)=J_{|n|}(j_{|n|,k}r)e^{in\theta}\quad\text{with eigenvalue}\quad j_{|n|,k}^2,
\]
indexed by $n\in \mathbb{Z}$ and $k\in \mathbb{N}$. Three examples of Dirichlet eigenfunctions for the disc appear in \cref{fig:eigenfunctions}. From this perspective, P\'olya's conjecture for the disc becomes a question about the distribution of the zeros of integer-order Bessel functions.

\section{P\'olya's conjecture for the disc}\label{sec:polya_on_disc}

\begin{proof}[Proof of P\'olya's conjecture for the disc]

We work in the space $\ell^2(\mathbb{N})$ of square-summable sequences and denote its standard basis by $e_k$. After noticing that \cref{eq:bessel_power_series} gives
\[
	\alpha J_\alpha(r)=\frac{r}{2}(J_{\alpha-1}(r)+J_{\alpha+1}(r)),
\]
we are naturally led to consider the \textit{Bessel recurrence operator}
\[
	B_r=D-\frac{r}{2}(S+S^*), \quad\text{where}\quad De_k=ke_k\quad \text{and} \quad Se_k=e_{k+1}.
\]
This operator is self-adjoint with compact resolvent, hence we may apply the spectral theorem to deduce its eigenvectors form an orthogonal basis of $\ell^2(\mathbb{N})$. 

Fix $r>0$ and $\alpha\in\mathbb{R}$, then set $b_\alpha(r)=(J_{\alpha+1}(r),J_{\alpha+2}(r),\dots)$, which one quickly confirms to be nonzero and in the domain of $B_r$ again by \cref{eq:bessel_power_series}. We compute
\[
	B_r\left(b_\alpha(r)\right)=-\alpha b_\alpha(r)+\frac{r}{2}J_\alpha(r)e_1.
\]
The additional term on the right-hand side appears because the very first entry of the sequence has no entry before it to complete the cancellation. It follows that $-\alpha\in \operatorname{Spec}B_r$ whenever $J_\alpha(r)=0$.

Conversely, if $B_rv=-\alpha v$ for some $\alpha\in \mathbb{R}$ and nonzero $v\in \ell^2(\mathbb{N})$, observe
\[
	0=\langle b_\alpha(r),(B_r+\alpha) v\rangle=\langle (B_r+\alpha)b_\alpha(r),v\rangle=\frac{r}{2}J_\alpha(r)\langle e_1, v\rangle.
\]
But $\langle e_1,v\rangle$ cannot vanish, as the eigenvalue equation gives a recursive expression for each term of $v$ which would then imply that $v=0$. We conclude not only that each eigenspace of $B_r$ has dimension at most one, but also that, remarkably,
\[
	-\alpha\in \operatorname{Spec}B_r \quad\text{if and only if} \quad J_\alpha(r)=0.
\]
Our problem is thus reduced to the task of understanding the eigenvalues of $B_r$. 

Since the eigenvalues are simple, we may unambiguously define the $k$th eigenvalue $\mu_k(r)$ of $B_r$ and its corresponding normalized eigenvector $v_k(r)$, and then compute
\[
	\mu_k'(r)=\langle B_r' v_k(r), v_k(r)\rangle=-\langle Sv_k(r), v_k(r)\rangle.
\]
Denote by $P$ the orthogonal projection onto $e_1$, and observe
\[
	[B_r,S]=[D,S]-\frac{r}{2}[S^*,S]=S-\frac{r}{2}P.
\]
Since $\langle [B_r,S]v_k(r),v_k(r)\rangle=0$, combining the two previous equations leads to
\[
	\mu_k'(r)=-\frac{r}{2}\|Pv_k(r)\|^2<0\quad\text{when}\quad r>0.
\]
In particular, the spectral curves of $B_r$ are monotonically decreasing. Since $\mu_k(0)=k$, conclude
\begin{equation}
	\begin{aligned}
		N(\lambda)&=\sum_{0<r\leq \sqrt{\lambda}}\#(\operatorname{Spec}B_r\cap \mathbb{Z} )\\&=\sum_{k=1}^\infty \lfloor k-\mu_k(\sqrt\lambda)\rfloor
< \int_0^{\sqrt\lambda} \frac{r}{2}\sum_k\|Pv_k(r)\|^2 \, dr=\lambda/4,
	\end{aligned}
\end{equation}
where the last step follows by applying Parseval's identity to $e_1$ in the basis $\{v_k\}_{k=1}^\infty$. This is exactly P\'olya's conjectured bound in the case of the disc.
\end{proof}

\begin{figure}[htbp]
	\centering
	\includegraphics{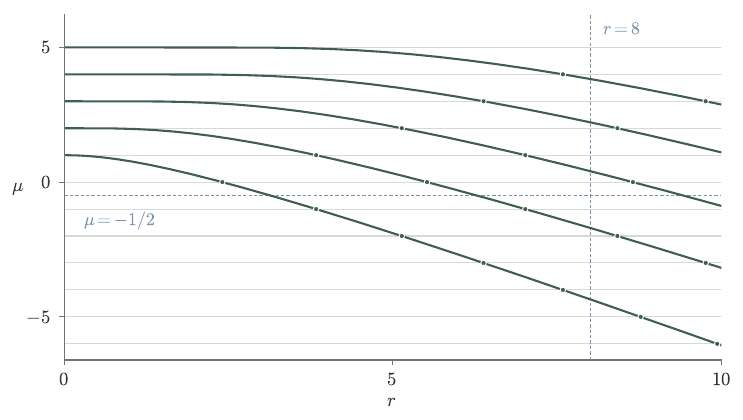}
	\caption{The spectral curves $\mu_k(r)$, $1\leq k\leq 5$, of $B_r$. The marked points at integer values correspond to Dirichlet eigenvalues of the disc. To prove P\'olya's inequality, we apply Parseval's identity using the basis associated to the intersection of these curves with a given vertical line, illustrated here at $r=8$. To prove Rayleigh's formula, we replicate this approach for the intersection of these curves with a horizontal line instead, illustrated here at $\mu=-1/2$.}
	\label{fig:spectral-curves}
\end{figure}

\section{Rayleigh's formula and the Basel problem}\label{sec:rayleigh}

The proof of P\'olya's conjecture for the disc, as presented in the previous section, concludes with an application of Parseval's identity in the eigenbasis of $B_r$. We may instead replicate this approach by working in an eigenbasis associated to a fixed eigenvalue, varying now the $r$ parameter. This idea is illustrated in \cref{fig:spectral-curves}.

To this end, note first that all spectral curves intersect the line $\mu=-\alpha$, for $\alpha>-1$, at exactly two points, which are negatives of each other. This is confirmed after conjugating $B_r$ by the unitary operator $e_k\mapsto (-1)^ke_k$ to obtain $\operatorname{Spec}B_r=\operatorname{Spec}B_{-r}$.  And although the corresponding eigenvectors $\{v_k(\pm j_{\alpha,k})\}_{k\in \mathbb{N}}$ need not form an orthogonal basis of $\ell^2(\mathbb{N})$, a simple transformation fixes this. Indeed, the vectors
\[
	w_k^\pm=(D+\alpha)^{1/2}v_k(\pm j_{\alpha,k})
\]
are the eigenvectors of
\[
	(D+\alpha)^{-1/2}(S+S^*)(D+\alpha)^{-1/2}.
\]
This operator is injective, compact and self-adjoint, so the spectral theorem once again applies and $\{w_k^\pm\}_{k\in \mathbb{N}}$ forms an orthogonal basis of $\ell^2(\mathbb{N})$.

Following the reasoning of the previous section, we compute
\[
	\|w_k^\pm\|^2=\langle (D+\alpha)v_k(\pm j_{\alpha,k}), v_k(\pm j_{\alpha,k})\rangle =\frac{j_{\alpha,k}^2}{2}\| Pv_k(\pm j_{\alpha,k})\|^2
\]
and
\[
	\|Pw_k^\pm\|^2=(1+\alpha)\|Pv_k(\pm j_{\alpha,k})\|^2.
\]
We apply Parseval's identity to $e_1$ in this new basis to deduce
\[
	1=\sum_{k,\pm}\frac{\|Pw_k^\pm\|^2}{\|w_k^\pm\|^2}=\sum_k\frac{4(1+\alpha)}{j_{\alpha,k}^2},
\]
which rearranges to
\begin{equation}
	\sum_{k=1}^\infty\frac{1}{j_{\alpha,k}^2}=\frac{1}{4(1+\alpha)}.
\end{equation}
This elegant fact is exactly \textit{Rayleigh's formula} \cite{Rayleigh1873}. In particular, when $\alpha=1/2$, we have $J_{1/2}(r)=\sqrt{2/(\pi r)}\sin r$, hence $j_{1/2,k}=k\pi$ and \cref{eq:Basel} follows.

\section{Acknowledgments et cetera}\label{sec:acknowledgments}

I am sincerely grateful to Tara Abrishami, Spencer Dembner, Josef Greilhuber, Iosif Polterovich, and Eha Srivastava, either for their feedback on the early versions of this draft, or for the many stimulating conversations which influenced this project, or for both. I am also thankful to my advisor, Rafe Mazzeo, for his patient guidance.

I obtained the proofs presented in \cref{sec:polya_on_disc,sec:rayleigh} in collaboration with ChatGPT and Claude, and then wrote everything here myself. While the approach to the proof in \cref{sec:polya_on_disc} draws strongly from the ideas in the recently posted \cite{TangWang2026}, the perspective suggested by this Bessel recurrence operator is not new. Consult Section 4 of \cite{StampachStovicek2014} for a comparable proof of Rayleigh's formula and a discussion of the history of these methods. Note also that, while I was preparing this article, a very similar, independently obtained proof of P\'olya's conjecture for the disc appeared in \cite{Baur2026}, which also presents several interesting further consequences.

\bibliographystyle{amsplain}
\bibliography{arxiv}

\end{document}